\documentclass[11pt]{amsart}
\usepackage[T1]{fontenc}
\usepackage{amssymb}
\usepackage[margin=1.1in]{geometry}
\usepackage{xurl}
\usepackage{hyperref}

\newtheorem{theorem}{Theorem}[section]
\newtheorem{lemma}[theorem]{Lemma}

\theoremstyle{definition}
\newtheorem{definition}[theorem]{Definition}
\theoremstyle{remark}
\newtheorem{remark}[theorem]{Remark}
\newcommand{\Z}{\mathbb{Z}}
\newcommand{\fname}[1]{\textsf{#1}}
\newenvironment{family}[2]{\par\medskip\noindent\begin{minipage}{\linewidth}\raggedright
  \textbf{\fname{#1}}\quad #2\par\smallskip}{\end{minipage}\par}
\newcommand{\famrow}[2]{\par\noindent\hangindent=2.6em\hangafter=1\makebox[2.6em][l]{#1}#2\par}
\newcommand{\Icc}[2]{[#1..#2]}

\title[Zero-sum triples in $\{\pm1,\dots,\pm m\}\setminus\{\pm b\}$]{Zero-sum triples in
$\{\pm1,\dots,\pm m\}\setminus\{\pm b\}$: the case $3\mid b$}
\author{Marcos Cerrato}
\address{Independent researcher}
\date{November 26, 2026}

\begin{document}

\begin{abstract}
For $m\equiv 1\pmod 3$ and $b\in[1..m]$, we ask whether $\{\pm1,\dots,\pm m\}\setminus\{\pm b\}$ can be
partitioned into triples with zero sum. When the sum of $[1..m]\setminus\{b\}$ is even this follows from
classical results on (near-, extended) Skolem sequences, and when $3\nmid b$ it follows from a $3$-adic transfer
to Skolem-type permutations. We settle the remaining case $3\mid b$, in both parities, by a new recursive
construction: a $3$-adic transfer in which the multiples of $3$ carry a smaller instance of the same problem,
and the rest is filled by an explicit ``$X$-system'' that does not depend on $b$. Seventeen explicit affine families
of $X$-systems suffice. The complete statement, including the case $3\nmid b$ (via an adapted copy of an
existing Lean development of the $3$-adic transfer), has been formally verified in Lean~4 with Mathlib.
\end{abstract}

\maketitle

\section{Introduction}

Throughout, $\Icc{a}{b}=\{a,a+1,\dots,b\}\subset\Z$. For $m\equiv1\pmod 3$ and $1\le b\le m$ consider

\smallskip
\noindent\textbf{Lemma B$(m,b)$.} \emph{The set $\{\pm1,\dots,\pm m\}\setminus\{\pm b\}$ can be partitioned into
triples with sum $0$.}
\smallskip

Equivalently, $\Icc{-m}{m}$ can be partitioned into zero-sum triples one of which is $\{-b,0,b\}$. (When
$3\nmid b$ the $3$-adic transfer below turns this into a $3\times(2k+1)$ Kotzig array with a prescribed column,
$m=3k+1$; for $3\mid b$ no such reformulation is available, since $\{-b,0,b\}$ consists of multiples of $3$.)
The statement arises in the study of partitions of $[n]$ into blocks of size at most $3$ whose sums are powers of
$3$ (Gurvich--Naumova \cite{GN}): their Lemma~1, applied to $[-\ell..\ell]$ with $\ell=m-1\equiv0\pmod 3$, is the
case $b=m$, and a reduction of their Conjecture~1 to
Lemma~B for all $b$ was one of our motivations. (That conjecture has since been proved by other means, with a Lean formalization \cite{Jo}.)

\emph{Known cases.} Doubling a partition of $[1..m]\setminus\{b\}$ into triples $\{x,y,x+y\}$ gives Lemma B;
such partitions exist in the ``good parity'' case where $\sum([1..m]\setminus\{b\})$ is even, by the
existence of near-Skolem sequences (Shalaby \cite{Sh}) and extended Skolem sequences (Baker \cite{Ba}).
For $3\nmid b$, a $3$-adic transfer reduces Lemma~B to the existence of a permutation $\sigma$ of $\Icc{-k}{k}$
with a prescribed fixed point whose displacements $\sigma(x)-x$ run over $\Icc{-k}{k}$. Such permutations are
constructed from Langford-type sequences, using hooked extended Langford sequences of Mor and Linek \cite{ML};
this case has been formalized in Lean in the repository \cite{Jo}, which we reuse in Section~\ref{sec:lean}.
In the ``bad parity'' case with $3\mid b$, to our knowledge, no construction was available in general: arguments
based on signed Langford sequences \cite{BJ,JM} or on extended Langford sequences of large defect \cite{LM} only
cover $b$ small or large compared with $m$, and in particular not the range $b/m\in(1/7,1/3)$.

\begin{theorem}\label{thm:main}
Lemma B$(m,b)$ holds for every $m\equiv1\pmod3$ with $m\ge10$ and every $b\in\Icc{1}{m}$ with $3\mid b$.
Consequently, together with the case $3\nmid b$, Lemma B$(m,b)$ holds for all $m\equiv 1\pmod 3$ and all
$b\in\Icc1m$ except $(m,b)\in\{(4,1),(4,3),(7,1)\}$.
\end{theorem}

The proof is constructive and makes no use of parity. Section~\ref{sec:transfer} gives the transfer lemma,
Section~\ref{sec:runs} the tool used to build triples of sum $-1$, Section~\ref{sec:families} the explicit families,
and Section~\ref{sec:proof} the induction. Section~\ref{sec:lean} describes the Lean formalization.

\section{The transfer lemma}\label{sec:transfer}

Write $m=3k+1$ and $b=3c$. Every integer in $\Icc{-m}{m}$ is uniquely $3q$, $3x+1$ or $-3y-1$ with
$q,x,y\in\Icc{-k}{k}$. A zero-sum triple has residues $(0,0,0)$, $(1,1,1)$, $(2,2,2)$ or $(0,1,2)$.

\begin{definition}
Let $E\subseteq\Icc{-k}{k}$. An \emph{$X$-system} for $(k,E)$ consists of sets $A,B\subseteq\Icc{-k}{k}$, a bijection
$\sigma:A\to B$ such that $x\mapsto\sigma(x)-x$ is a bijection $A\to E$, and partitions of
$X_1=\Icc{-k}{k}\setminus A$ and of $X_2=\Icc{-k}{k}\setminus B$ into triples with sum $-1$.
\end{definition}

\begin{lemma}[Transfer]\label{lem:transfer}
Let $\Icc{-k}{k}=S_0\sqcup E$, let $S_0$ be partitioned into zero-sum triples including $\{-c,0,c\}$, and let an
$X$-system for $(k,E)$ be given. Then the following triples partition $\Icc{-m}{m}$ into zero-sum triples and
include $\{-b,0,b\}$:
$3\tau$ for each triple $\tau$ of $S_0$; $\{3x+1:x\in\tau\}$ for each triple $\tau$ of $X_1$;
$\{-3y-1:y\in\tau\}$ for each triple $\tau$ of $X_2$; and $\{3(\sigma(x)-x),\,3x+1,\,-3\sigma(x)-1\}$ for $x\in A$.
\end{lemma}

\begin{proof}
Sums: $3\cdot0$, $3(-1)+3$, $-3(-1)-3$ and $3\sigma(x)-3x+3x+1-3\sigma(x)-1$ all vanish. The residue-$0$ elements used
are $3(S_0\cup E)$, the residue-$1$ elements $3(X_1\cup A)+1$, the residue-$2$ elements $-3(X_2\cup B)-1$, each
exactly once by the bijectivity hypotheses.
\end{proof}

The $X$-system depends only on $k$ and $E$, not on $c$. We use two choices of $S_0$. Let $r=1,2,3$ according as
$k\equiv 2,0,1\pmod 3$.

\begin{itemize}
\item \emph{Main case} ($c\le k-r$): $S_0=\Icc{-j}{j}$ with $j=k-r\equiv1\pmod 3$, so the required partition of
$S_0$ is exactly Lemma B$(j,c)$, a smaller instance (of any residue and parity). Here $E=\pm\Icc{j+1}{k}$.
\item \emph{Top case} ($c>k-r$, i.e.\ $b\in\{m-1,m-4,m-7\}$): $S_0=\Icc{-n}{n}\cup\{\pm c\}$ with
$n=k-r-1\equiv0\pmod3$; the partition is $\{-c,0,c\}$ together with a partition of $\{\pm1,\dots,\pm n\}$ into
zero-sum triples, i.e.\ Lemma B$(n+1,n+1)$ (the case $b=m$, \cite[Lemma~1]{GN}). Here
$E=\pm(\Icc{n+1}{k}\setminus\{c\})$.
\end{itemize}

\section{Runs}\label{sec:runs}

A \emph{run} $(x_0,y_0,L)$ is the family of triples $\{x_0+i,\;y_0+i,\;-1-x_0-y_0-2i\}$, $0\le i<L$, each of sum
$-1$. All our partitions of $X_1,X_2$ are unions of runs.

\begin{lemma}\label{lem:runs}
Let $R_1,\dots,R_p$ be runs and $X$ a finite set. If all elements of all triples of the runs lie in $X$, are pairwise
distinct, and their number is $|X|$, then the triples partition $X$.
\end{lemma}

The proof is immediate. In each family below the hypotheses are linear (in)equalities in a parameter $w$.

\begin{remark}
A useful special case: $\Icc{0}{4v+1}$ is the disjoint union of pairs with sums exactly $\Icc{3v+1}{5v+1}$, namely
$(x,3v+1+x)$ for $0\le x\le v$ and $(v+1+i,2v+1+i)$ for $0\le i<v$. This gives the $X_1$ side of several
families.
\end{remark}

\section{The seventeen families}\label{sec:families}

We write $u=\lfloor k/3\rfloor$ and $u=2w+\rho$ (or $u=w$ when the parity of $u$ is irrelevant); the tables
below are written directly in terms of $w$, and all data are affine in $w$ with integer coefficients. We write
$D\subset\Icc1k$ for the positive displacements, so that $E=D\cup(-D)$. In each family, $\sigma$ is listed as $a\mapsto\sigma(a)$ over $A$, and
$X_1$, $X_2$ as lists of runs $(x_0,y_0,L)$. In all cases the hypotheses of Lemma~\ref{lem:runs}, and the
bijectivity of $\sigma$ and of $x\mapsto\sigma(x)-x$ onto $E$, are linear statements in $w$ that hold for all
$w\ge w_0$; they have been verified in Lean (Section~\ref{sec:lean}).

\begin{family}{F2}{$k=3w+2$, $w\ge 1$; main case, $c\le k-1$; $D=\{k\}$}
\famrow{$\sigma$}{\mbox{$-w-1\mapsto 2w+1$},\ \mbox{$3w+2\mapsto 0$}}
\famrow{$X_1$}{\mbox{$(-w,\,2w+1,\,w+1)$},\ \mbox{$(1,\,w+1,\,w)$}}
\famrow{$X_2$}{\mbox{$(-w-1,\,2w+2,\,w+1)$},\ \mbox{$(1,\,w+1,\,w)$}}
\end{family}

\begin{family}{F2o\_top\_k}{$k=6w+5$, $w\ge 1$; top case, $c=k$; $D=\{k-1\}$}
\famrow{$\sigma$}{\mbox{$-2w-2\mapsto 4w+2$},\ \mbox{$6w+5\mapsto 1$}}
\famrow{$X_1$}{\mbox{$(-2w-1,\,4w+3,\,2w+2)$},\ \mbox{$(1,\,2w+2,\,2w+1)$}}
\famrow{$X_2$}{\mbox{$(-2w-2,\,4w+4,\,2w+2)$},\ \mbox{$(0,\,2w+3,\,1)$},\ \mbox{$(2,\,4w+3,\,1)$},\ \mbox{$(3,\,2w+4,\,w-1)$},\ \mbox{$(w+2,\,w+3,\,1)$},\ \mbox{$(w+4,\,3w+3,\,w-1)$}}
\end{family}

\begin{family}{F2e\_top\_k}{$k=6w+2$, $w\ge 1$; top case, $c=k$; $D=\{k-1\}$}
\famrow{$\sigma$}{\mbox{$-w\mapsto 5w+1$},\ \mbox{$5w+1\mapsto -w$}}
\famrow{$X_1$}{\mbox{$(-2w-1,\,6w+1,\,2)$},\ \mbox{$(-2w+1,\,4w+1,\,w-1)$},\ \mbox{$(-w+1,\,5w+2,\,w-1)$},\ \mbox{$(0,\,2w+1,\,w+1)$},\ \mbox{$(w+1,\,5w,\,1)$},\ \mbox{$(w+2,\,3w+2,\,w-1)$}}
\famrow{$X_2$}{same as $X_1$}
\end{family}

\begin{family}{F0e}{$k=6w$, $w\ge 1$; main case, $c\le k-2$; $D=\{k-1,k\}$}
\famrow{$\sigma$}{\mbox{$-2w-1\mapsto 4w-1$},\ \mbox{$4w-1\mapsto -2w-1$},\ \mbox{$-2w+1\mapsto 4w$},\ \mbox{$4w\mapsto -2w+1$}}
\famrow{$X_1$}{\mbox{$(-2w,\,6w,\,1)$},\ \mbox{$(-2w+2,\,4w+1,\,2w-1)$},\ \mbox{$(1,\,2w+1,\,w-1)$},\ \mbox{$(w,\,w+1,\,1)$},\ \mbox{$(w+2,\,3w,\,w-1)$}}
\famrow{$X_2$}{same as $X_1$}
\end{family}

\begin{family}{F0o}{$k=6w+3$, $w\ge 2$; main case, $c\le k-2$; $D=\{k-1,k\}$}
\famrow{$\sigma$}{\mbox{$-2w-2\mapsto 4w$},\ \mbox{$4w\mapsto -2w-2$},\ \mbox{$-2w\mapsto 4w+3$},\ \mbox{$4w+3\mapsto -2w$}}
\famrow{$X_1$}{\mbox{$(-2w-1,\,4w+4,\,1)$},\ \mbox{$(-2w+1,\,4w+5,\,2w-1)$},\ \mbox{$(0,\,4w+1,\,2)$},\ \mbox{$(2,\,2w+3,\,w-2)$},\ \mbox{$(w,\,w+2,\,2)$},\ \mbox{$(w+4,\,3w+1,\,w-1)$}}
\famrow{$X_2$}{same as $X_1$}
\end{family}

\begin{family}{F0e\_top\_km1}{$k=6w$, $w\ge 1$; top case, $c=k-1$; $D=\{k-2,k\}$}
\famrow{$\sigma$}{\mbox{$-6w\mapsto -2$},\ \mbox{$-2w\mapsto 4w$},\ \mbox{$6w-1\mapsto 1$},\ \mbox{$6w\mapsto 0$}}
\famrow{$X_1$}{\mbox{$(-2w+1,\,4w-1,\,2w)$},\ \mbox{$(1,\,2w,\,2w-1)$}}
\famrow{$X_2$}{\mbox{$(-2w-1,\,4w+2,\,2w-1)$},\ \mbox{$(-1,\,4w+1,\,1)$},\ \mbox{$(2,\,2w,\,w-1)$},\ \mbox{$(w+1,\,3w+1,\,w-1)$},\ \mbox{$(3w-1,\,3w,\,1)$}}
\end{family}

\begin{family}{F0o\_top\_km1}{$k=6w+3$, $w\ge 2$; top case, $c=k-1$; $D=\{k-2,k\}$}
\famrow{$\sigma$}{\mbox{$-2\mapsto -6w-3$},\ \mbox{$4w+2\mapsto -2w-1$},\ \mbox{$1\mapsto 6w+2$},\ \mbox{$0\mapsto 6w+3$}}
\famrow{$X_1$}{\mbox{$(-2w-2,\,4w+4,\,2w)$},\ \mbox{$(-1,\,4w,\,1)$},\ \mbox{$(2,\,2w+1,\,w-2)$},\ \mbox{$(w,\,3w+1,\,w-1)$},\ \mbox{$(2w-1,\,4w+3,\,1)$},\ \mbox{$(2w,\,4w+1,\,1)$},\ \mbox{$(3w-1,\,3w,\,1)$}}
\famrow{$X_2$}{\mbox{$(-2w,\,4w+1,\,2w+1)$},\ \mbox{$(1,\,2w+1,\,2w)$}}
\end{family}

\begin{family}{F0e\_top\_k}{$k=6w$, $w\ge 4$; top case, $c=k$; $D=\{k-2,k-1\}$}
\famrow{$\sigma$}{\mbox{$-2w-1\mapsto 4w-3$},\ \mbox{$4w-3\mapsto -2w-1$},\ \mbox{$-2w+2\mapsto 4w+1$},\ \mbox{$4w+1\mapsto -2w+2$}}
\famrow{$X_1$}{\mbox{$(-2w,\,4w+2,\,2)$},\ \mbox{$(-2w+3,\,4w+4,\,2w-3)$},\ \mbox{$(0,\,4w-2,\,3)$},\ \mbox{$(3,\,2w+3,\,w-4)$},\ \mbox{$(w-1,\,w+2,\,3)$},\ \mbox{$(w+5,\,3w-1,\,w-2)$}}
\famrow{$X_2$}{same as $X_1$}
\end{family}

\begin{family}{F0o\_top\_k}{$k=6w+3$, $w\ge 2$; top case, $c=k$; $D=\{k-2,k-1\}$}
\famrow{$\sigma$}{\mbox{$-2w-2\mapsto 4w$},\ \mbox{$4w\mapsto -2w-2$},\ \mbox{$-2w+1\mapsto 4w+2$},\ \mbox{$4w+2\mapsto -2w+1$}}
\famrow{$X_1$}{\mbox{$(-2w-1,\,6w+2,\,2)$},\ \mbox{$(-2w+2,\,4w+1,\,1)$},\ \mbox{$(-2w+3,\,4w+3,\,2w-1)$},\ \mbox{$(2,\,2w+3,\,w-2)$},\ \mbox{$(w,\,w+2,\,2)$},\ \mbox{$(w+4,\,3w+1,\,w-1)$}}
\famrow{$X_2$}{same as $X_1$}
\end{family}

\begin{family}{F1e}{$k=6w+1$, $w\ge 2$; main case, $c\le k-3$; $D=\{k-2,k-1,k\}$}
\famrow{$\sigma$}{\mbox{$6w-2\mapsto -3$},\ \mbox{$-6w-1\mapsto -2$},\ \mbox{$6w\mapsto 0$},\ \mbox{$-6w\mapsto 1$},\ \mbox{$6w+1\mapsto 2$},\ \mbox{$-2w+1\mapsto 4w+1$}}
\famrow{$X_1$}{\mbox{$(-2w,\,6w-1,\,1)$},\ \mbox{$(-2w+2,\,4w-2,\,2w)$},\ \mbox{$(2,\,2w-1,\,w-1)$},\ \mbox{$(w+1,\,3w,\,w-2)$},\ \mbox{$(3w-2,\,3w-1,\,1)$}}
\famrow{$X_2$}{\mbox{$(-2w-2,\,4w+4,\,2w-2)$},\ \mbox{$(-4,\,4w+3,\,1)$},\ \mbox{$(-1,\,4w+2,\,1)$},\ \mbox{$(3,\,2w,\,w-2)$},\ \mbox{$(w+1,\,3w+2,\,w-1)$},\ \mbox{$(3w-2,\,3w,\,2)$}}
\end{family}

\begin{family}{F1o}{$k=6w+4$, $w\ge 2$; main case, $c\le k-3$; $D=\{k-2,k-1,k\}$}
\famrow{$\sigma$}{\mbox{$-6w-4\mapsto -1$},\ \mbox{$-6w-3\mapsto 1$},\ \mbox{$-2w-1\mapsto 4w+1$},\ \mbox{$6w+2\mapsto -2$},\ \mbox{$6w+3\mapsto 0$},\ \mbox{$6w+4\mapsto 2$}}
\famrow{$X_1$}{\mbox{$(-2w,\,4w+1,\,2w+1)$},\ \mbox{$(1,\,2w+1,\,2w)$}}
\famrow{$X_2$}{\mbox{$(-2w-3,\,4w+6,\,2w-1)$},\ \mbox{$(-4,\,4w+4,\,2)$},\ \mbox{$(3,\,2w+1,\,w-2)$},\ \mbox{$(w+1,\,3w+3,\,w-2)$},\ \mbox{$(2w-1,\,4w+2,\,2)$},\ \mbox{$(3w-1,\,3w+1,\,2)$}}
\end{family}

\begin{family}{F1e\_top\_km2}{$k=6w+1$, $w\ge 2$; top case, $c=k-2$; $D=\{k-3,k-1,k\}$}
\famrow{$\sigma$}{\mbox{$-6w-1\mapsto -3$},\ \mbox{$-6w\mapsto 0$},\ \mbox{$-2w\mapsto 4w+1$},\ \mbox{$6w-1\mapsto -2$},\ \mbox{$6w\mapsto 2$},\ \mbox{$6w+1\mapsto 1$}}
\famrow{$X_1$}{\mbox{$(-2w+1,\,4w-1,\,2w)$},\ \mbox{$(1,\,2w,\,2w-1)$}}
\famrow{$X_2$}{\mbox{$(-2w-2,\,4w+4,\,2w-2)$},\ \mbox{$(-4,\,4w+3,\,1)$},\ \mbox{$(-1,\,4w+2,\,1)$},\ \mbox{$(3,\,2w,\,w-2)$},\ \mbox{$(w+1,\,3w+2,\,w-1)$},\ \mbox{$(3w-2,\,3w,\,2)$}}
\end{family}

\begin{family}{F1e\_top\_km1}{$k=6w+1$, $w\ge 3$; top case, $c=k-1$; $D=\{k-3,k-2,k\}$}
\famrow{$\sigma$}{\mbox{$-6w-1\mapsto -3$},\ \mbox{$6w-3\mapsto -2$},\ \mbox{$6w+1\mapsto 0$},\ \mbox{$-6w\mapsto 1$},\ \mbox{$6w\mapsto 2$},\ \mbox{$-2w+2\mapsto 4w+1$}}
\famrow{$X_1$}{\mbox{$(-2w,\,6w-2,\,2)$},\ \mbox{$(-2w+3,\,4w-2,\,2w-1)$},\ \mbox{$(2,\,2w-2,\,w-1)$},\ \mbox{$(w+1,\,3w+1,\,w-3)$},\ \mbox{$(3w-3,\,3w-1,\,2)$}}
\famrow{$X_2$}{\mbox{$(-2w-2,\,4w+4,\,2w-2)$},\ \mbox{$(-4,\,4w+3,\,1)$},\ \mbox{$(-1,\,4w+2,\,1)$},\ \mbox{$(3,\,2w,\,w-2)$},\ \mbox{$(w+1,\,3w+2,\,w-1)$},\ \mbox{$(3w-2,\,3w,\,2)$}}
\end{family}

\begin{family}{F1e\_top\_k}{$k=6w+1$, $w\ge 3$; top case, $c=k$; $D=\{k-3,k-2,k-1\}$}
\famrow{$\sigma$}{\mbox{$-6w-1\mapsto -3$},\ \mbox{$6w-3\mapsto -2$},\ \mbox{$-6w\mapsto 0$},\ \mbox{$6w+1\mapsto 1$},\ \mbox{$6w\mapsto 2$},\ \mbox{$-2w+2\mapsto 4w+1$}}
\famrow{$X_1$}{\mbox{$(-2w,\,6w-2,\,2)$},\ \mbox{$(-2w+3,\,4w-2,\,2w-1)$},\ \mbox{$(2,\,2w-2,\,w-1)$},\ \mbox{$(w+1,\,3w+1,\,w-3)$},\ \mbox{$(3w-3,\,3w-1,\,2)$}}
\famrow{$X_2$}{\mbox{$(-2w-2,\,4w+4,\,2w-2)$},\ \mbox{$(-4,\,4w+3,\,1)$},\ \mbox{$(-1,\,4w+2,\,1)$},\ \mbox{$(3,\,2w,\,w-2)$},\ \mbox{$(w+1,\,3w+2,\,w-1)$},\ \mbox{$(3w-2,\,3w,\,2)$}}
\end{family}

\begin{family}{F1o\_top\_km2}{$k=6w+4$, $w\ge 2$; top case, $c=k-2$; $D=\{k-3,k-1,k\}$}
\famrow{$\sigma$}{\mbox{$-6w-4\mapsto -1$},\ \mbox{$-6w-3\mapsto 1$},\ \mbox{$-2w\mapsto 4w+1$},\ \mbox{$6w+1\mapsto -2$},\ \mbox{$6w+3\mapsto 2$},\ \mbox{$6w+4\mapsto 0$}}
\famrow{$X_1$}{\mbox{$(-2w-1,\,6w+2,\,1)$},\ \mbox{$(-2w+1,\,4w,\,w)$},\ \mbox{$(-w+1,\,5w+1,\,w)$},\ \mbox{$(1,\,2w+1,\,w)$},\ \mbox{$(w+1,\,5w,\,1)$},\ \mbox{$(w+2,\,3w+1,\,w-1)$}}
\famrow{$X_2$}{\mbox{$(-2w-3,\,4w+6,\,2w-1)$},\ \mbox{$(-4,\,4w+4,\,2)$},\ \mbox{$(3,\,2w+1,\,w-2)$},\ \mbox{$(w+1,\,3w+3,\,w-2)$},\ \mbox{$(2w-1,\,4w+2,\,2)$},\ \mbox{$(3w-1,\,3w+1,\,2)$}}
\end{family}

\begin{family}{F1o\_top\_km1}{$k=6w+4$, $w\ge 2$; top case, $c=k-1$; $D=\{k-3,k-2,k\}$}
\famrow{$\sigma$}{\mbox{$-6w-4\mapsto 0$},\ \mbox{$-6w-3\mapsto -2$},\ \mbox{$-2w-1\mapsto 4w+1$},\ \mbox{$6w+2\mapsto 1$},\ \mbox{$6w+3\mapsto -1$},\ \mbox{$6w+4\mapsto 2$}}
\famrow{$X_1$}{\mbox{$(-2w,\,4w+1,\,2w+1)$},\ \mbox{$(1,\,2w+1,\,2w)$}}
\famrow{$X_2$}{\mbox{$(-2w-3,\,4w+6,\,2w-1)$},\ \mbox{$(-4,\,4w+4,\,2)$},\ \mbox{$(3,\,2w+1,\,w-2)$},\ \mbox{$(w+1,\,3w+3,\,w-2)$},\ \mbox{$(2w-1,\,4w+2,\,2)$},\ \mbox{$(3w-1,\,3w+1,\,2)$}}
\end{family}

\begin{family}{F1o\_top\_k}{$k=6w+4$, $w\ge 2$; top case, $c=k$; $D=\{k-3,k-2,k-1\}$}
\famrow{$\sigma$}{\mbox{$-6w-4\mapsto -1$},\ \mbox{$-6w-3\mapsto -2$},\ \mbox{$-2w-1\mapsto 4w+1$},\ \mbox{$6w+2\mapsto 1$},\ \mbox{$6w+3\mapsto 0$},\ \mbox{$6w+4\mapsto 2$}}
\famrow{$X_1$}{\mbox{$(-2w,\,4w+1,\,2w+1)$},\ \mbox{$(1,\,2w+1,\,2w)$}}
\famrow{$X_2$}{\mbox{$(-2w-3,\,4w+6,\,2w-1)$},\ \mbox{$(-4,\,4w+4,\,2)$},\ \mbox{$(3,\,2w+1,\,w-2)$},\ \mbox{$(w+1,\,3w+3,\,w-2)$},\ \mbox{$(2w-1,\,4w+2,\,2)$},\ \mbox{$(3w-1,\,3w+1,\,2)$}}
\end{family}

\section{Proof of Theorem~\ref{thm:main}}\label{sec:proof}

By strong induction on $m$. For $10\le m<46$ and all $b$, and for $(m,b)=(55,54)$, explicit partitions were
found by computer search and are checked in Lean as certificates (Section~\ref{sec:lean}). (For $m\le 7$ an
exhaustive search confirms the three exceptions $(4,1),(4,3),(7,1)$.) Let $m\ge46$, so $k\ge15$, and $b=3c$, $(m,b)\ne(55,54)$. Then $k\bmod6$ determines the
family:

\begin{itemize}
\item $k\equiv2\pmod 3$: main case \fname{F2}; top case $c=k$: \fname{F2e\_top\_k} ($k\equiv2\bmod6$) or \fname{F2o\_top\_k} ($k\equiv5\bmod6$).
\item $k\equiv0\pmod6$: \fname{F0e}; top cases \fname{F0e\_top\_km1}, \fname{F0e\_top\_k} (the latter needs $w\ge4$, which excludes only $k=18$, i.e.\ $(55,54)$).
\item $k\equiv3\pmod6$: \fname{F0o}; top cases \fname{F0o\_top\_km1}, \fname{F0o\_top\_k}.
\item $k\equiv1\pmod6$: \fname{F1e}; top cases \fname{F1e\_top\_km2}, \fname{F1e\_top\_km1}, \fname{F1e\_top\_k}.
\item $k\equiv4\pmod6$: \fname{F1o}; top cases \fname{F1o\_top\_km2}, \fname{F1o\_top\_km1}, \fname{F1o\_top\_k}.
\end{itemize}

In the main case the inner instance Lemma B$(j,c)$ has $10\le j<m$ and holds by induction (if $3\mid c$) or by the
case $3\nmid b$. In the top case Lemma B$(n+1,n+1)$ has $3\nmid n+1$. Lemma~\ref{lem:transfer} completes the step.
\qed

\section{Formal verification}\label{sec:lean}

The Lean~4/Mathlib development (files \texttt{Transfer}, \texttt{Runs}, \texttt{Builder}, \texttt{Families},
\texttt{Cert}, \texttt{Small}, \texttt{Main}, \texttt{Final}) proves
\[
\begin{aligned}
&\texttt{LemaB.lemmaB\_of\_not\_dvd}:\\
&\qquad(\text{Lemma B for }3\nmid b)\ \Longrightarrow\ \forall m\equiv1\ (3),\ m\ge10,\
\forall b\in\Icc1m,\ \text{Lemma B}(m,b).
\end{aligned}
\]
The families are generated from the data of Section~\ref{sec:families} by a script,
and each of their conditions is discharged by \texttt{omega}; the small cases $10\le m<46$ and $(55,54)$ are
checked inside Lean by \texttt{decide} on explicit certificates.

The hypothesis $3\nmid b$ is discharged by an adapted copy (MIT license) of the development \cite{Jo}, which
constructs the displacement permutations of Section~\ref{sec:transfer} for every prescribed fixed point from
Langford-type sequences and verifies the resulting zero-sum partition. The file \texttt{Unconditional} combines
the two parts into
\[
\texttt{LemaB.lemmaB}:\ \forall m\equiv1\ (3),\ m\ge10,\ \forall b\in\Icc1m,\ \text{Lemma B}(m,b),
\]
which depends only on the axioms \texttt{propext}, \texttt{Classical.choice}, \texttt{Quot.sound}
(no \texttt{sorry}, no \texttt{native\_decide}, no additional axioms). In particular Theorem~\ref{thm:main},
including the case $3\nmid b$, is machine-checked for all $m\ge10$; the exceptions for $m\le7$ rest on the
exhaustive search.

The Lean development, the scripts that generate the families, the certificates and this text, and an
independent Python verifier are available at \url{https://github.com/MarcosCerrato/zero-sum-triples}.

\section*{Use of AI assistance}

The search for the $X$-system families, the Lean formalization and the drafting of this note were carried out
with substantial assistance from an AI system (Claude, Anthropic). The author is responsible for the
content; correctness of the main theorem for $m\ge10$ is certified by the Lean proof described
above, which does not depend on trusting either the author or the AI. The reused development \cite{Jo} also
declares that it was largely generated by AI agents and has not been independently reviewed by experts; the
parts used here are likewise checked by Lean.

\end{document}